\documentclass[11pt, a4paper]{article}
\pdfoutput=1
\usepackage[a4paper, margin=2.6cm]{geometry}
\usepackage{amsmath, amssymb, amsthm, mathtools}
\usepackage{booktabs}
\usepackage{array}
\usepackage{hyperref}
\usepackage{colonequals}
\usepackage{tikz}

\definecolor{pull0}{HTML}{56B4E9}
\definecolor{pull1}{HTML}{E69F00}
\definecolor{pull2}{HTML}{009E73}
\definecolor{pull3}{HTML}{CC79A7}

\DeclareMathOperator{\HJ}{HJ}
\DeclareMathOperator{\AG}{AG}
\DeclareMathOperator{\mult}{mult}

\theoremstyle{plain}
\newtheorem{theorem}{Theorem}[section]
\newtheorem{corollary}[theorem]{Corollary}
\newtheorem{lemma}[theorem]{Lemma}
\newtheorem{proposition}[theorem]{Proposition}

\theoremstyle{definition}
\newtheorem{definition}[theorem]{Definition}
\newtheorem{example}[theorem]{Example}

\theoremstyle{remark}
\newtheorem{remark}[theorem]{Remark}
\newtheorem{question}[theorem]{Open Question}

\title{Tic-Tac-Toe of Width $4$ Is a First-Player Win\\ in Every Dimension at Least $3$}
\author{Kevin Guan\\[2pt]
\normalsize Princeton University\\
\normalsize\href{mailto:kevinguan@princeton.edu}{\texttt{kevinguan@princeton.edu}}}
\date{}

\begin{document}
\maketitle

\begin{abstract}
In $n^d$ tic-tac-toe, two players alternately claim cells of $\{0, \dots, n-1\}^d$, and the first to occupy all $n$ cells of a winning line wins. We prove that for width $n = 4$, the first player wins $4^d$ for every integer $d \ge 4$ via an explicit strategy requiring at most $25$ moves, independent of $d$. Our results hold on $\{0, 1, 2, 3\}^I$ for every index set $I$ with $|I| \ge 4$, finite or infinite. Previously, $4^d$ was known to be a draw for $d \le 2$, a first-player win for $d = 3$ by Patashnik's computer-assisted proof, and a non-constructive first-player win for $d$ at least the Hales--Jewett number $\HJ(4, 2)$, leaving all intermediate dimensions open. Combined with these results, our theorem shows that $4^d$ is a first-player win if and only if $d \ge 3$. First, we prove that any winning strategy on a finite board using forced sequences of threats prevents the second player from creating a counter-threat outside the embedded board, and therefore lifts to higher dimensions. Second, by identifying coordinates on which the opening moves take equal values, we reduce all dimensions $d \ge 4$ simultaneously to $109\,649$ positions in dimension at most $8$. These finite positions are resolved by computer search, checked by an independent verifier, and formally verified together with the main theorem in Lean~4.
\end{abstract}

\section{Introduction}

Fix integers $n \ge 2$ and $d \ge 1$. In the positional game $n^d$, the $d$-dimensional tic-tac-toe game of width $n$, players X (first) and O (second) alternately claim unclaimed cells of $\{0, \dots, n-1\}^d$. A \emph{winning line} (or \emph{line}) is a geometric line of $n$ cells: as $t$ runs from $0$ to $n - 1$, each coordinate is constant, equal to $t$, or equal to $n - 1 - t$, with at least one coordinate non-constant. The first player to own all $n$ cells of a line wins; otherwise the game ends in a draw.

By the classical strategy-stealing argument---an extra stone cannot hurt X, so O cannot have a winning strategy---every finite board $n^d$ is either a first-player win or a draw. The central problem is to determine, for each fixed width $n$, the dimensions $d$ in which X wins.

For each $n \ge 2$, the \emph{Hales--Jewett number} $\HJ(n, 2)$ is the least $d$ such that every $2$-coloring of $\{0, \dots, n-1\}^d$ contains a monochromatic line. By the Hales--Jewett theorem~\cite{HJ63}, $\HJ(n, 2)$ is finite, so no drawn final position exists for $d \ge \HJ(n, 2)$, and strategy stealing guarantees a win for X. However, this argument gives neither an explicit strategy nor a practical threshold. Beck~\cite[Section~3]{Beck08} highlights how little is known for $n = 5$, asking whether $5^4$ is a first-player win and calling known upper bounds on the least winning dimension ``embarrassingly poor.''

Previously, the winning dimensions of $n^d$ were completely classified only for $n \in \{2, 3\}$:
\begin{itemize}
    \item For $n = 2$, any two cells form a line, so $2^1$ is a draw and X wins on move~$2$ for all $d \ge 2$.
    \item For $n = 3$, $3^1$ and $3^2$ are draws while $\HJ(3, 2) = 3$, so X wins $3^d$ if and only if $d \ge 3$.
    \item For $n = 4$, $4^1$ and $4^2$ are draws, and Patashnik~\cite{Pat80} proved via computer search that X wins $4^3$ (``Qubic''); see also Allis and Schoo~\cite{AS92}. For high dimensions, X wins for $d \ge \HJ(4, 2)$; upper bounds on the combinatorial Hales--Jewett number give $\HJ(4, 2) \le 10^{11}$~\cite{Lav16} and, more recently, $\HJ(4, 2) \le 134$~\cite{Mou26}.
\end{itemize}

The intermediate range $4 \le d < \HJ(4, 2)$ has resisted both direct search and Ramsey theory. $2$-colorings of $4^d$ without a monochromatic line exist for $d \in \{4, 5, 6\}$~\cite{GH02, CFR26}, placing these dimensions beyond the Hales--Jewett argument. Moreover, a first-player win in dimension $d$ does not obviously lift to dimension $d + 1$. Adding coordinates introduces new lines for both players, which may allow O to abandon a lower-dimensional slice and complete a line elsewhere before X wins within the slice. Golomb and Hales~\cite[Section~8]{GH02} conjectured that the winning dimensions exhibit \emph{row convexity}: for fixed width $n$, if $n^d$ is a draw, then $n^{d-1}$ is also a draw.

Our main result settles width $4$ by an explicit strategy independent of Patashnik's proof.

\begin{theorem}\label{thm:main}
For every integer $d \ge 4$, the first player wins $4^d$, and can do so within $25$ moves of the first player, independent of $d$.
\end{theorem}

\begin{corollary}\label{cor:main}
For every integer $d \ge 1$, the game $4^d$ is a first-player win if and only if $d \ge 3$. Consequently, the row-convexity hypothesis of Golomb and Hales holds for $n = 4$.
\end{corollary}

\begin{proof}
Combine Theorem~\ref{thm:main} for $d \ge 4$ with Patashnik's theorem~\cite{Pat80} for $d = 3$ and the elementary fact that $4^1$ and $4^2$ are draws.
\end{proof}

Width $4$ is thus the first width whose winning dimensions are completely determined and include dimensions admitting drawn final positions. Moreover, our proof of Theorem~\ref{thm:main} applies directly to $\{0, 1, 2, 3\}^I$ for every infinite index set $I$, with the same $25$-move bound.

Avadhanam and Jena~\cite{AJ21} define the \emph{win number} $w(n)$ as the least $d_0$ such that X wins $n^d$ for all $d \ge d_0$. Because row convexity remains open for $n \ge 5$, it is not known in general whether this eventual winning dimension $w(n)$ equals the least winning dimension of $n^d$; Corollary~\ref{cor:main} establishes that both values equal $3$ for $n = 4$. An analogous threshold problem for tic-tac-toe on affine spaces over finite fields is studied in~\cite{BGL26}. Patashnik~\cite{Pat80} previously recorded two heuristic threshold conjectures, modifying proposals of Gammill and Citrenbaum~\cite{Beck08}: that $n^d$ is a draw if and only if the board has more cells than lines, and that X wins whenever $d > n$. Both are consistent with Corollary~\ref{cor:main} for $n = 4$, though both have infinitely many counterexamples~\cite[Section~34]{Beck08}.

\paragraph{Overview of the proof.}
To prevent O from winning outside a lower-dimensional sub-board, we restrict X to \emph{threat-based} winning strategies: whenever O is not forced to block a threat, any reply outside the sub-board allows X to win via a forced sequence of threats within the sub-board. Section~\ref{sec:lines} establishes that any line outside a sub-board obtained by setting groups of coordinates equal meets the sub-board in at most one cell (Lemma~\ref{lem:lines}). Section~\ref{sec:lifting} uses this to prove Theorem~\ref{thm:lifting}, lifting any threat-based win to all higher-dimensional (or infinite-dimensional) boards. Section~\ref{sec:compression} collapses arbitrary O replies in all dimensions $d \ge 4$ into finitely many configurations in dimension at most $8$ (Proposition~\ref{prop:compress}). Section~\ref{sec:computation} tabulates X's first few moves up to symmetry, deduces Theorem~\ref{thm:main} by resolving the resulting configurations via computer search (Proposition~\ref{prop:comp}), and summarizes the verification in Rust and Lean~4.

\section{Lines and Sub-Boards}\label{sec:lines}

From now on, fix width $n = 4$ and let $Q \colonequals \{0, 1, 2, 3\}$. Write $\bar{a} \colonequals 3 - a$ for each $a \in Q$; since $|Q|$ is even, $a \neq \bar{a}$ for every $a \in Q$.

For any non-empty index set $I$ (finite or infinite), the board is $Q^I$, the set of all functions from $I$ to $Q$. A \emph{line} of $Q^I$ is a $4$-element subset $L = \{L(0), L(1), L(2), L(3)\} \subseteq Q^I$ for which there exist disjoint subsets $A^+, A^- \subseteq I$, not both empty, and constants $\gamma_i \in Q$ for $i \in I \setminus (A^+ \cup A^-)$, such that for every $t \in Q$ and $i \in I$,
\[
L(t)_i = \begin{cases}
t & \text{if } i \in A^+, \\
\bar{t} & \text{if } i \in A^-, \\
\gamma_i & \text{if } i \in I \setminus (A^+ \cup A^-).
\end{cases}
\]
We call $A^+ \cup A^-$ the \emph{active set} of $L$. Exchanging $A^+$ and $A^-$ yields the same line, parameterized by $\bar{t}$.

\begin{example}\label{ex:line}
On $Q^3$, taking $A^+ = \{1\}$, $A^- = \{3\}$, and $\gamma_2 = 1$ gives the line $\{013, 112, 211, 310\}$.
\end{example}

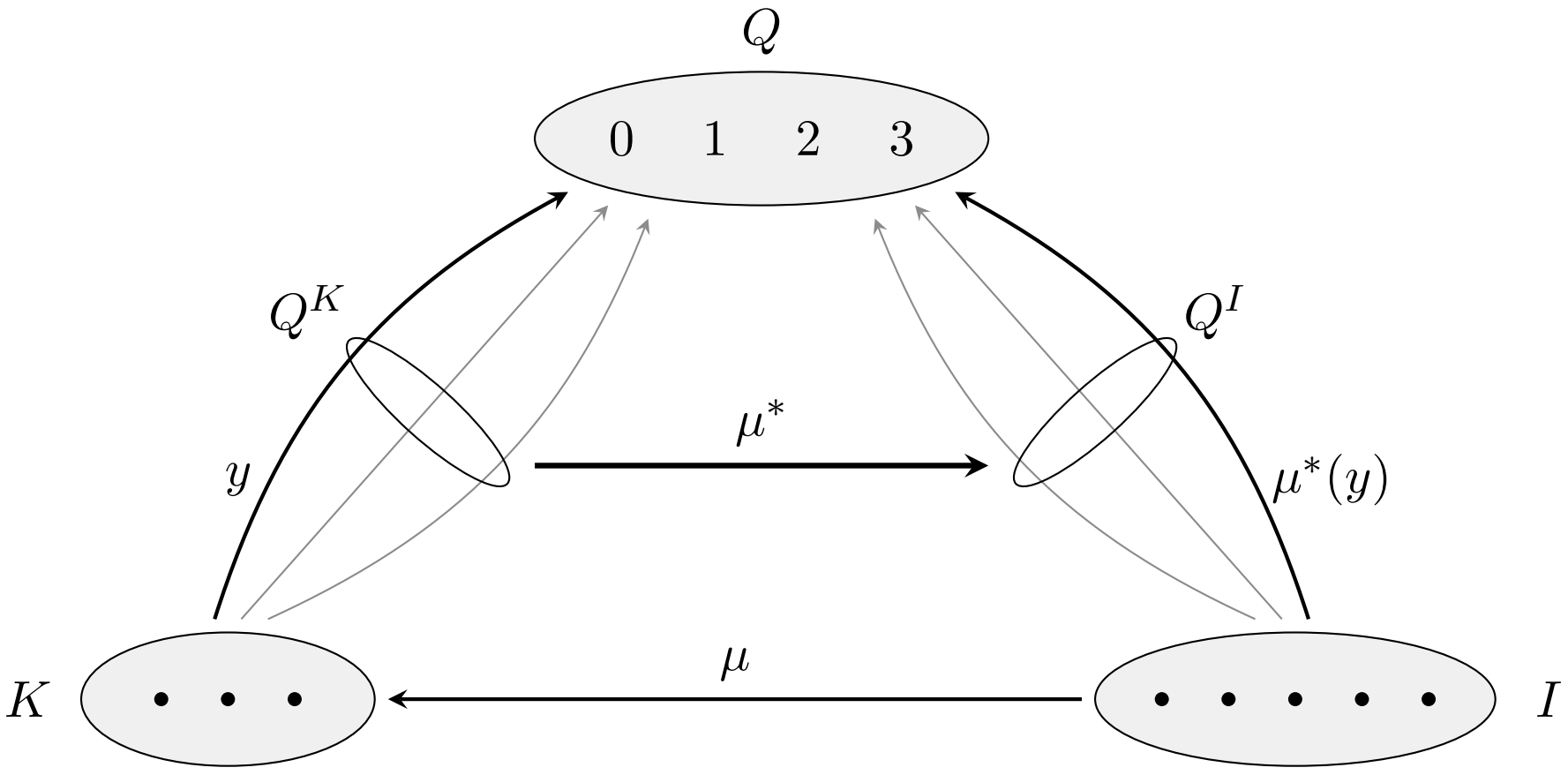
\begin{figure}[ht]
\centering
\begin{tikzpicture}[>=stealth, set/.style={draw, fill=black!6}, other/.style={->, black!45}]
\draw[set] (0,4.2) ellipse (1.7 and 0.5);
\foreach \s in {0,...,3} \node at (-1.05+0.7*\s,4.2) {$\s$};
\node at (0,5) {$Q$};
\draw[set] (-4,0) ellipse (1.1 and 0.5);
\foreach \x in {-4.5,-4,-3.5} \fill (\x,0) circle (1.5pt);
\node at (-5.5,0) {$K$};
\draw[set] (4,0) ellipse (1.5 and 0.5);
\foreach \x in {3,3.5,4,4.5,5} \fill (\x,0) circle (1.5pt);
\node at (5.9,0) {$I$};
\draw[->, thick] (-4.1,0.6) to[bend left=22] node[left, pos=0.25] {$y$} (-1.45,3.8);
\draw[other] (-3.9,0.6) to (-1.15,3.7);
\draw[other] (-3.7,0.6) to[bend right=22] (-0.85,3.6);
\draw[->, thick] (4.1,0.6) to[bend right=22] node[right, pos=0.25] {$\mu^*(y)$} (1.45,3.8);
\draw[other] (3.9,0.6) to (1.15,3.7);
\draw[other] (3.7,0.6) to[bend left=22] (0.85,3.6);
\draw[rotate around={-42:(-2.5,2.15)}] (-2.5,2.15) ellipse (0.8 and 0.2);
\draw[rotate around={42:(2.5,2.15)}] (2.5,2.15) ellipse (0.8 and 0.2);
\node at (-3.4,2.9) {$Q^K$};
\node at (3.4,2.9) {$Q^I$};
\draw[->, very thick] (-1.7,1.75) -- node[above] {$\mu^*$} (1.7,1.75);
\draw[->, thick] (2.4,0) -- node[above] {$\mu$} (-2.8,0);
\end{tikzpicture}
\caption{The sets $I$, $K$, $Q$ and the maps between them. Each arrow from $K$ to $Q$ is a cell of $Q^K$, and each arrow from $I$ to $Q$ is a cell of $Q^I$. The map $\mu$ sends elements of $I$ to elements of $K$, whereas $\mu^*$ sends cells of $Q^K$ to cells of $Q^I$, taking each cell $y \colon K \to Q$ to a cell $\mu^*(y) \colon I \to Q$.}
\label{fig:maps}
\end{figure}

Given non-empty index sets $I, K$ and a surjection $\mu \colon I \to K$, define the \emph{pullback map} $\mu^* \colon Q^K \to Q^I$ by $\mu^*(y) \colonequals y \circ \mu$ for $y \in Q^K$ (see Figure~\ref{fig:maps}). Since $\mu$ is surjective, each entry $y_k$ is recovered as $\mu^*(y)_i$ for any $i \in I$ with $\mu(i) = k$; hence $\mu^*$ is injective and maps every line of $Q^K$ to a line of $Q^I$. Its image
\[
T_\mu \colonequals \mu^*(Q^K) = \{x \in Q^I : x_i = x_j \text{ whenever } \mu(i) = \mu(j)\}
\]
consists of all cells constant on each \textit{fiber} $\mu^{-1}(k)$, $k \in K$, and is called a \emph{sub-board} of $Q^I$.

\begin{figure}[ht]
\centering
\begin{tikzpicture}[line join=round, >=stealth, font=\footnotesize]
\begin{scope}[shift={(0,1.9)}]
  \foreach \a in {0,...,3} \foreach \b in {0,...,3} {
    \pgfmathtruncatemacro\tint{25+20*\b}
    \draw[fill=pull\a!\tint!white] (0.9*\a,0.9*\b) rectangle +(0.9,0.9);
    \node at (0.9*\a+0.45,0.9*\b+0.45) {$\a\b$};
  }
  \draw[->] (0,-0.25) -- (1.1,-0.25) node[right] {$y_1$};
  \draw[->] (-0.25,0) -- (-0.25,1.1) node[above] {$y_2$};
  \node[font=\normalsize] at (1.8,4.1) {$Q^2$};
\end{scope}
\draw[->, thick] (4.2,3.7) -- node[above, font=\normalsize] {$\mu^*$} (5.6,3.7);
\begin{scope}[shift={(6.6,0)}]
  \foreach \c in {0,...,3} {
    \begin{scope}[shift={(0,2*\c)}, x={(0.95cm,0cm)}, y={(0.42cm,0.42cm)}]
      \pgfmathtruncatemacro\tint{25+20*\c}
      \foreach \a in {0,...,3} {
        \fill[pull\a!\tint!white] (\a,\c) -- ++(1,0) -- ++(0,1) -- ++(-1,0) -- cycle;
        \node[font=\scriptsize] at (\a+0.5,\c+0.5) {$\a\c\c$};
      }
      \foreach \t in {0,...,4} \draw (\t,0) -- (\t,4) (0,\t) -- (4,\t);
      \node[right] at (4.3,2) {$x_3 = \c$};
    \end{scope}
  }
  \begin{scope}[x={(0.95cm,0cm)}, y={(0.42cm,0.42cm)}]
    \draw[->] (0,-0.5) -- (1.2,-0.5) node[right] {$x_1$};
    \draw[->] (-0.3,0) -- (-0.3,1.6) node[above] {$x_2$};
  \end{scope}
  \node[font=\normalsize] at (2.75,8.05) {$Q^3$};
\end{scope}
\end{tikzpicture}
\caption{The pullback map $\mu^*(y_1 y_2) = y_1 y_2 y_2$ for $I = \{1, 2, 3\}$, $K = \{1, 2\}$, and $\mu$ sending $1 \mapsto 1$ and $2, 3 \mapsto 2$. Left: the board $Q^2$. Right: the board $Q^3$, drawn as its four slices $x_3 = 0, 1, 2, 3$. Each cell of $Q^2$ and its image in $Q^3$ have the same color; the colored cells on the right form the sub-board $T_\mu = \{x \in Q^3 : x_2 = x_3\}$.}
\label{fig:pullback}
\end{figure}
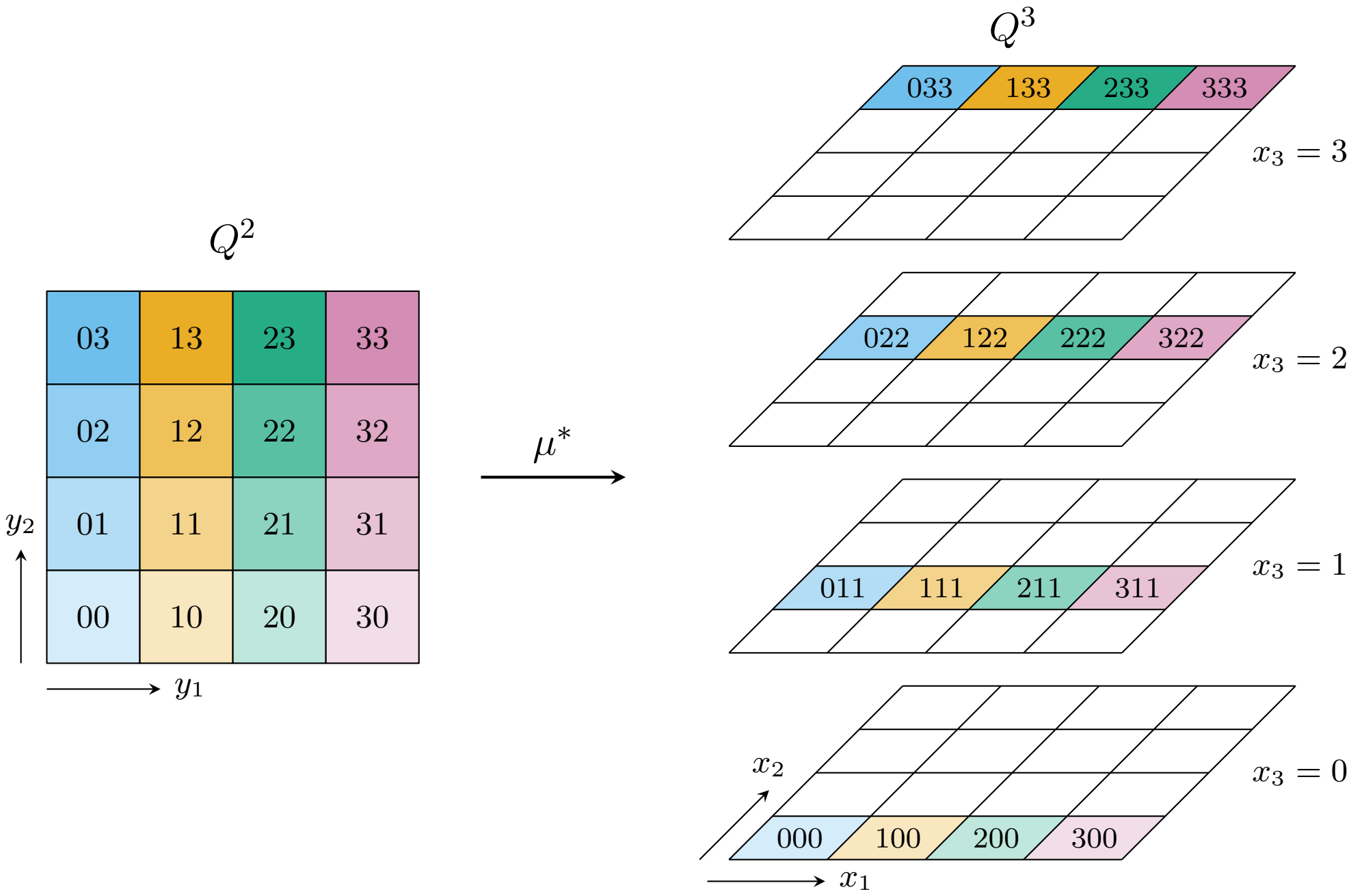

\begin{example}\label{ex:pullback}
If $I = \{1, \dots, 5\}$, $K = \{1, \dots, 4\}$, and $\mu$ fixes $1, 2, 3$ while sending $4, 5 \mapsto 4$, then $\mu^*(y_1 y_2 y_3 y_4) = y_1 y_2 y_3 y_4 y_4$ embeds $Q^4$ as the diagonal slice $\{x \in Q^5 : x_4 = x_5\}$. Figure~\ref{fig:pullback} shows a smaller example, embedding $Q^2$ in $Q^3$.
\end{example}

\begin{lemma}\label{lem:lines}
Let $I$ and $K$ be non-empty index sets, and let $\mu \colon I \to K$ be a surjection.
\begin{enumerate}
    \item[(a)] Two distinct cells of $Q^I$ lie on at most one common line.
    \item[(b)] If a line $L$ of $Q^I$ contains two distinct cells in $T_\mu$, then $L = \mu^*(L')$ for a unique line $L'$ of $Q^K$. In particular, every line not contained in $T_\mu$ intersects $T_\mu$ in at most one cell.
\end{enumerate}
\end{lemma}

\begin{proof}
(a) Suppose distinct cells $x = L(s)$ and $y = L(t)$ ($s \neq t$) lie on a line $L$. Its active set is $A^+ \cup A^- = \{i \in I : x_i \neq y_i\}$, which is non-empty. Fixing $i_0 \in A^+ \cup A^-$ and exchanging $A^+$ with $A^-$ if necessary, we may assume $i_0 \in A^+$, which fixes $s = x_{i_0}$ and $t = y_{i_0}$. For every other $i \in A^+ \cup A^-$, we have $i \in A^+$ if $x_i = s$ and $i \in A^-$ if $x_i = \bar{s}$, which are mutually exclusive since $s \neq \bar{s}$. On each inactive coordinate $i$, $\gamma_i = x_i$. Hence $x$ and $y$ uniquely determine $L$.

(b) Let $L$ be a line of $Q^I$ containing distinct cells $L(s), L(t) \in T_\mu$ ($s \neq t$). Fix any $i, j \in I$ with $\mu(i) = \mu(j)$. Since $L(s), L(t) \in T_\mu$, we have $L(s)_i = L(s)_j$ and $L(t)_i = L(t)_j$:
\begin{itemize}
    \item if exactly one of $i, j$ were active, one coordinate would vary between $s$ and $t$ while the other remained constant, a contradiction;
    \item if $i \in A^+$ and $j \in A^-$, then $s = L(s)_i = L(s)_j = \bar{s}$, contradicting $s \neq \bar{s}$.
\end{itemize}
Hence $i$ and $j$ belong to the same set among $A^+$, $A^-$, and $I \setminus (A^+ \cup A^-)$, with equal constants $\gamma_i = \gamma_j$ when inactive. Consequently, $L(u)_i = L(u)_j$ for every $u \in Q$. Since $i, j$ were arbitrary, we have $L(u) \in T_\mu$ for all $u \in Q$. Since $\mu$ is surjective, each $k \in K$ has a non-empty fiber $\mu^{-1}(k)$ contained in $A^+$, in $A^-$, or in $I \setminus (A^+ \cup A^-)$ with a single constant value $\gamma'_k$. Setting $B^+ \colonequals \mu(A^+)$ and $B^- \colonequals \mu(A^-)$ gives disjoint subsets of $K$, not both empty, which together with the constants $\gamma'_k$ define a line $L'$ of $Q^K$ satisfying $\mu^*(L') = L$. Uniqueness of $L'$ follows from the injectivity of $\mu^*$.
\end{proof}

\section{Threat-Based Wins and the Lifting Theorem}\label{sec:lifting}

Let $I$ be a non-empty index set. A \emph{position} on $Q^I$ is a pair $P = (X, O)$ of disjoint finite subsets of $Q^I$ such that neither $X$ nor $O$ contains a line. A cell $c \in Q^I \setminus (X \cup O)$ is \emph{empty}; it is a \emph{winning cell} of X (respectively, O) if $X \cup \{c\}$ (respectively, $O \cup \{c\}$) contains a line.

\begin{definition}[Forced win]\label{def:forced}
Let $P = (X, O)$ be a position on $Q^I$ with X to move. A \emph{forced win} from $P$ is a sequence of distinct empty cells
\[
(x_1, o_1, x_2, o_2, \dots, x_{r-1}, o_{r-1}, x_r)
\]
for some integer $r \ge 1$ such that, when X and O alternately play these cells starting from $P$:
\begin{enumerate}
    \item[(i)] after each move $x_m$ ($1 \le m \le r$), player O has no winning cell;
    \item[(ii)] for each $1 \le m < r$, after move $x_m$, the cell $o_m$ is a winning cell of X;
    \item[(iii)] after move $x_r$, player X has at least two distinct winning cells.
\end{enumerate}
\end{definition}

A forced win of length $r$ wins in at most $r + 1$ moves: after each $x_m$ ($m < r$), O has no immediate win and must block at $o_m$; after $x_r$, O can block only one of X's two winning cells. In particular, a move creating two winning cells for X while leaving O with none is a forced win with $r = 1$. Next, we define a class of positions from which X's winning strategy lifts to higher dimensions.

\begin{definition}[Threat-based win]\label{def:W}
We define $\mathcal{W}$ inductively as the smallest class of positions with X to move (on any board $Q^K$, $K \neq \emptyset$) that is closed under two rules. First, every position with a forced win belongs to $\mathcal{W}$. Second, $P = (X, O)$ on $Q^K$ belongs to $\mathcal{W}$ if there is an empty cell $y \in Q^K$ such that, after X plays $y$, player O has no winning cell and one of the following holds:
\begin{enumerate}
    \item[(a)] player X has a winning cell $c \in Q^K$, and the position after O plays $c$ lies in $\mathcal{W}$;
    \item[(b)] if O were to pass, allowing X to move immediately, then X would have a forced win, and for every empty cell $z \in Q^K$, the position after O plays $z$ lies in $\mathcal{W}$.
\end{enumerate}
We call a position in $\mathcal{W}$ a \emph{threat-based win}.
\end{definition}

By induction on the definition of $\mathcal{W}$, X wins on $Q^K$ from every position in $\mathcal{W}$: in~(a), O must block at $c$ or lose immediately, leaving a position in $\mathcal{W}$; and in~(b), every legal O reply $z \in Q^K$ leaves a position in $\mathcal{W}$. When lifting such strategies to $Q^I$ (Theorem~\ref{thm:lifting}), X can even afford to let O start with one extra stone outside $T_\mu$, provided that stone is isolated from $T_\mu$ in the following sense.

\begin{definition}[Isolated cell]\label{def:isolated}
Let $I$ and $K$ be non-empty index sets, let $\mu \colon I \to K$ be a surjection, and let $q \in Q^I$. We say that $q$ is \emph{isolated from $T_\mu$} if $q \notin T_\mu$ and no line of $Q^I$ contains both $q$ and a cell of $T_\mu$.
\end{definition}

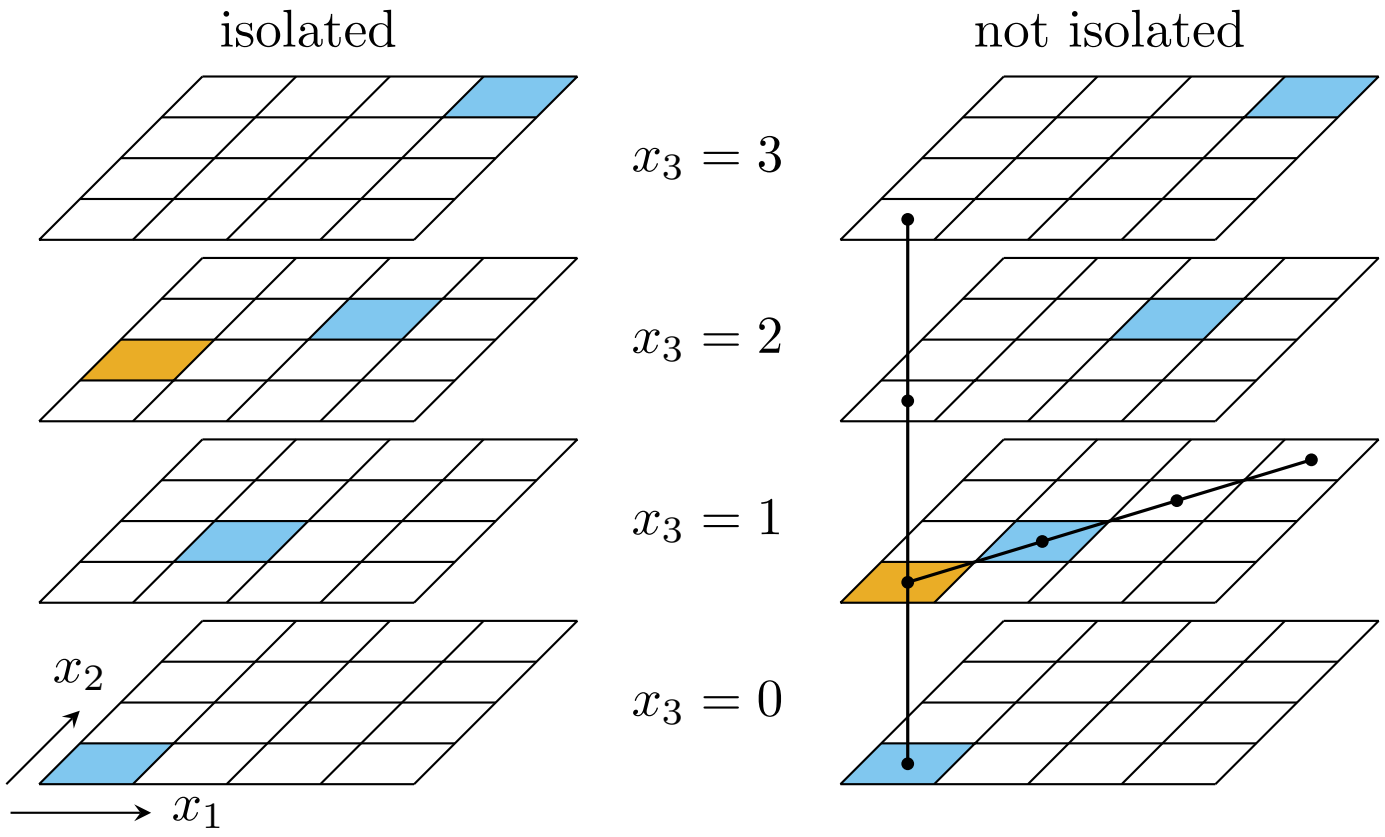
\begin{figure}[ht]
\centering
\begin{tikzpicture}[line join=round, >=stealth, font=\small]
\newcommand{\slices}[2]{
  \begin{scope}[x={(0.62cm,0cm)}, y={(0.27cm,0.27cm)}, z={(0cm,1.2cm)}]
    \foreach \a/\b/\c in {0/0/0,1/1/1,2/2/2,3/3/3} \fill[pull0!75!white] (\a,\b,\c) -- ++(1,0,0) -- ++(0,1,0) -- ++(-1,0,0) -- cycle;
    \foreach \a/\b/\c in {#1} \fill[pull1!85!white] (\a,\b,\c) -- ++(1,0,0) -- ++(0,1,0) -- ++(-1,0,0) -- cycle;
    \foreach \c in {0,...,3} \foreach \t in {0,...,4} \draw (\t,0,\c) -- (\t,4,\c) (0,\t,\c) -- (4,\t,\c);
    #2
  \end{scope}}
\slices{0/1/2}{
    \draw[->] (0,-0.7,0) -- (1.5,-0.7,0) node[right] {$x_1$};
    \draw[->] (-0.35,0,0) -- (-0.35,1.8,0) node[above] {$x_2$};}
\node at (1.78,5) {isolated};
\begin{scope}[shift={(5.3,0)}]
  \slices{0/0/1}{
    \draw[semithick] (0.5,0.5,0) -- (0.5,0.5,3) (0.5,0.5,1) -- (3.5,3.5,1);
    \foreach \a/\b/\c in {0/0/0,0/0/1,0/0/2,0/0/3,1/1/1,2/2/1,3/3/1} \fill (\a+0.5,\b+0.5,\c) circle[radius=1.2pt];}
  \node at (1.78,5) {not isolated};
\end{scope}
\foreach \c in {0,...,3} \node at (4.42,1.2*\c+0.54) {$x_3 = \c$};
\end{tikzpicture}
\caption{An isolated and a non-isolated cell of $Q^3$ for the sub-board $T_\mu = \{000, 111, 222, 333\}$, where $I = \{1, 2, 3\}$ and $|K| = 1$. The board is drawn as its four slices $x_3 = 0, 1, 2, 3$. Blue cells form $T_\mu$, and the orange cell is $q$. Left: $q = 012$, and no line through $q$ meets $T_\mu$. Right: $q = 001$, and the two lines drawn through $q$ meet $T_\mu$ at $000$ and $111$.}
\label{fig:isolated}
\end{figure}

Figure~\ref{fig:isolated} shows an example of each kind.

A simple sufficient condition for isolation will also be used in Section~\ref{sec:computation}: if $q \in Q^I$ takes at least three distinct values on some fiber $\mu^{-1}(k)$, then $q$ is isolated from $T_\mu$. Indeed, $q \notin T_\mu$. Suppose for contradiction that a line $L$ contains both $q = L(s)$ and $z = L(t) \in T_\mu$ ($s \neq t$). Since $L(t) \in T_\mu$ is constant on $\mu^{-1}(k)$, the fiber cannot contain both an index $i \in A^+$, where $L(t)_i = t$, and an index $j \in A^-$, where $L(t)_j = \bar{t}$, as $t \neq \bar{t}$. Consequently, the coordinates of $q$ in $\mu^{-1}(k)$ take at most two values: the constant value of $z$ on $\mu^{-1}(k)$, for inactive coordinates, and at most one active value ($s$ or $\bar{s}$), a contradiction.

\begin{example}\label{ex:isolated}
On $T_\mu = \{x \in Q^6 : x_4 = x_5 = x_6\}$, the cell $000012$ is isolated from $T_\mu$, whereas $000001$ is not, as it shares the line $\{000000, 000001, 000002, 000003\}$ with $000000 \in T_\mu$.
\end{example}

\begin{theorem}[Lifting Theorem]\label{thm:lifting}
Let $K$ be a finite non-empty index set, let $I$ be a non-empty index set, let $\mu \colon I \to K$ be a surjection, and let $P = (X, O)$ be a position on $Q^K$ belonging to $\mathcal{W}$. Then, with X to move, X has a winning strategy on $Q^I$ from $(\mu^* X, \mu^* O)$, and also from $(\mu^* X, \mu^* O \cup \{q\})$ for every cell $q \in Q^I$ isolated from $T_\mu$. Moreover, the number of moves X needs to win is bounded by a finite constant depending only on $P$.
\end{theorem}

\begin{proof}
Player X plays exclusively inside $T_\mu$, mirroring the strategy on $Q^K$. By induction on the definition of $\mathcal{W}$ (Definition~\ref{def:W}), it suffices to verify the theorem in each of the three clauses defining $\mathcal{W}$, assuming it already holds for the subsequent positions in clauses~(a) and~(b). To bound the number of moves, fix for each $P \in \mathcal{W}$ a clause of Definition~\ref{def:W} that it satisfies, with the corresponding moves, and define $M(P)$ recursively:
\begin{itemize}
    \item if $P$ has a forced win of length $r$, set $M(P) \colonequals r + 1$;
    \item in case~(a), with move $y$, forced reply $c$, and resulting position $P'$, set $M(P) \colonequals 1 + M(P')$;
    \item in case~(b), with move $y$, a forced win of length $r$ if O were to pass, and resulting positions $P_z$ after each empty reply $z \in Q^K$, set $M(P) \colonequals 1 + \max\big(r + 1,\, \max_{z} M(P_z)\big)$.
\end{itemize}
Since $K$ is finite, the maximum over $z$ is finite, so $M(P) < \infty$ depends only on $P$.

At every turn, the stones inside $T_\mu$ form the image of a position on $Q^K$ under $\mu^*$, and by Lemma~\ref{lem:lines}(b), the lines in $T_\mu$ are precisely the images of the lines of $Q^K$ under $\mu^*$, so threats inside $T_\mu$ match those on $Q^K$. Every line $L \not\subseteq T_\mu$ satisfies $|L \cap T_\mu| \le 1$ by Lemma~\ref{lem:lines}(b); thus $L$ can contain three O stones, and hence a winning cell for O, only if O holds at least two cells of $L$ outside $T_\mu$.

Assume the current position on $Q^I$ is $(\mu^* X, \mu^* O)$ or $(\mu^* X, \mu^* O \cup \{q\})$, with $q$ isolated from $T_\mu$. Initially, O holds at most one stone outside $T_\mu$---namely $q$, if present---so no line $L \not\subseteq T_\mu$ gives O a winning cell.

\emph{Base case.} If $P$ has a forced win $(x_1,\allowbreak o_1,\allowbreak \dots,\allowbreak x_r)$ on $Q^K$, then X plays $\mu^*(x_1)$, \dots, $\mu^*(x_r)$. While O replies at $\mu^*(o_m)$, O still holds at most one stone outside $T_\mu$, so no line $L \not\subseteq T_\mu$ gives O a winning cell, and no line inside $T_\mu$ does by Definition~\ref{def:forced}(i). If O ever fails to reply at $\mu^*(o_m)$, O cannot have just won, and X wins immediately at $\mu^*(o_m)$. After $\mu^*(x_r)$, X has two winning cells in $T_\mu$, and O has none, so X wins in at most $r + 1 = M(P)$ moves.

\emph{Case~(a).} Player X plays $\mu^*(y)$, leaving O with no winning cell on $Q^I$. If O does not reply at $\mu^*(c)$, X wins immediately at $\mu^*(c)$. Otherwise, the resulting position is the image of $P'$ under $\mu^*$, possibly with $q$. By the induction hypothesis applied to $P'$, X has a winning strategy from this position in at most $M(P')$ further moves, and hence wins in at most $1 + M(P') = M(P)$ moves in total.

\emph{Case~(b).} Player X plays $\mu^*(y)$, leaving O with no winning cell on $Q^I$, and O replies at an empty cell $z \in Q^I$.
\begin{itemize}
    \item If $z = \mu^*(z') \in T_\mu$ for an empty $z' \in Q^K$, the resulting position is $(\mu^* X', \mu^* O')$ or $(\mu^* X', \mu^* O' \cup \{q\})$ for $P_{z'} = (X', O') \in \mathcal{W}$. By the induction hypothesis applied to $P_{z'}$, X has a winning strategy from this position in at most $M(P_{z'})$ further moves, and hence wins in at most $1 + M(P_{z'}) \le M(P)$ moves in total.
    \item If $z \notin T_\mu$, X plays inside $T_\mu$ the image under $\mu^*$ of the forced win of length $r$ that X would have on $Q^K$ if O passed. Since $z, q \notin T_\mu$, every cell of this forced win lies in $T_\mu$ and remains empty. While O answers the threats inside $T_\mu$, the only O stones outside $T_\mu$ are $z$ and possibly $q$. A line $L \not\subseteq T_\mu$ giving O a winning cell would need two O stones outside $T_\mu$ and one inside $T_\mu$. Such a line would therefore contain $z$, $q$, and a cell of $T_\mu$, contradicting that $q$ is isolated from $T_\mu$. Thus O never acquires a winning cell, and ignoring any threat $\mu^*(o_m)$ loses immediately, so X wins in at most $1 + (r + 1) \le M(P)$ moves. \qedhere
\end{itemize}
\end{proof}

\section{Compressing All Dimensions to Finitely Many Positions}\label{sec:compression}

To apply Theorem~\ref{thm:lifting} across all $|I| \ge 4$, we compress an arbitrary O reply $q \in Q^I$ into one of finitely many configurations on a small finite board. First, we partition each fiber into sub-fibers on which $q$ is constant (\textit{fiber refinement}). Then, whenever two fibers agree on all existing stones, we reassign indices between them to reduce the number of sub-fibers without changing the position (\textit{twin reduction}).

Let $K_4 \colonequals \{1, 2, 3, 4\}$, and write cells of $Q^{K_4}$ as four-letter words, such as $0112$. For a quadruple $V = (V_1, V_2, V_3, V_4)$ of non-empty subsets of $Q$, define:
\begin{itemize}
    \item the finite index set $K(V) \colonequals \{(k, v) : k \in K_4,\, v \in V_k\}$, of size $\sum_{k=1}^4 |V_k|$;
    \item the surjection $\pi_V \colon K(V) \to K_4$ by $\pi_V(k, v) \colonequals k$;
    \item the cell $\rho_V \in Q^{K(V)}$ by $\rho_V(k, v) \colonequals v$.
\end{itemize}
Given a surjection $\mu \colon I \to K_4$ and an O reply $q \in Q^I$, we take $V_k$ to be the set of values $q$ takes on the fiber $\mu^{-1}(k)$. Splitting each fiber $\mu^{-1}(k)$ according to the value of $q$ yields a smaller fiber $\{i \in \mu^{-1}(k) : q_i = v\}$ for each pair $(k, v) \in K(V)$.

\begin{figure}[ht]
\centering
\begin{tikzpicture}[>=stealth, font=\small, set/.style={draw, fill=black!6}, elt/.style={->, black!45, shorten >=4pt, shorten <=4pt}]
\newcommand{\symbols}[1]{
  \begin{scope}[shift={#1}]
    \draw[set] (0,0) ellipse (1.6 and 0.5);
    \foreach \s in {0,...,3} {
      \fill[pull\s] (-1.05+0.7*\s,0.12) circle (2.5pt);
      \node[font=\footnotesize] at (-1.05+0.7*\s,-0.17) {$\s$};
    }
    \node at (0,0.8) {$Q$};
  \end{scope}}
\newcommand{\fibres}[1]{
  \draw[set] (#1,0) ellipse (0.55 and 1.9);
  \foreach \k/\h in {1/1.25,2/0.25,3/-0.75,4/-1.25} {
    \fill (#1,\h) circle (2pt);
    \node[left, font=\footnotesize] at (#1,\h) {$\k$};
  }
  \node at (#1,-2.2) {$K_4$};}
\newcommand{\indices}[1]{
  \draw[set] (#1,0) ellipse (0.55 and 1.9);
  \foreach \i/\h/\v in {1/1.25/0,2/0.75/0,3/0.25/2,4/-0.25/0,5/-0.75/1,6/-1.25/3} {
    \fill[pull\v] (#1,\h) circle (2.5pt);
    \node[right, font=\footnotesize] at (#1,\h) {$\i$};
  }
  \node at (#1,-2.2) {$I$};}
\symbols{(1.6,3.6)}
\fibres{0}
\indices{3.2}
\foreach \h/\g in {1.25/1.25,0.75/0.25,0.25/0.25,-0.25/0.25,-0.75/-0.75,-1.25/-1.25} \draw[elt] (3.2,\h) -- (0,\g);
\draw[->, thick] (0,2) to[bend left=15] node[left] {$y$} (0.5,3.05);
\draw[->, thick] (3.2,2) to[bend right=15] node[right] {$q$} (2.7,3.05);
\draw[->, thick] (2.5,-2.2) -- node[below] {$\mu$} (0.7,-2.2);
\begin{scope}[shift={(6.2,0)}]
  \symbols{(3.2,3.6)}
  \fibres{0}
  \draw[set] (3.2,0) ellipse (0.8 and 1.9);
  \foreach \k/\v/\h in {1/0/1.25,2/0/0.5,2/2/0,3/1/-0.75,4/3/-1.25} {
    \fill[pull\v] (3.2,\h) circle (2.5pt);
    \node[above, font=\scriptsize, inner sep=2.5pt] at (3.2,\h) {$(\k,\v)$};
  }
  \node at (3.2,-2.2) {$K(V)$};
  \indices{6.4}
  \foreach \h/\g in {1.25/1.25,0.75/0.5,0.25/0,-0.25/0.5,-0.75/-0.75,-1.25/-1.25} \draw[elt] (6.4,\h) -- (3.2,\g);
  \foreach \h/\g in {1.25/1.25,0.5/0.25,0/0.25,-0.75/-0.75,-1.25/-1.25} \draw[elt] (3.2,\h) -- (0,\g);
  \draw[->, thick] (0,2) to[bend left=15] node[above left] {$y$} (1.55,3.4);
  \draw[->, thick] (3.2,2) -- node[right] {$\rho_V$} (3.2,3);
  \draw[->, thick] (6.4,2) to[bend right=15] node[above right] {$q$} (4.85,3.4);
  \draw[->, thick] (5.9,-2.2) -- node[below] {$\mu_q$} (3.9,-2.2);
  \draw[->, thick] (2.5,-2.2) -- node[below] {$\pi_V$} (0.5,-2.2);
  \draw[->, thick] (6.4,-2.5) to[bend left=18] node[below] {$\mu$} (0,-2.5);
\end{scope}
\end{tikzpicture}
\caption{Fiber refinement for $q = 002013$, with dots colored by their value in $Q$. Left: $q \notin T_\mu$ because $q$ takes both $0$ and $2$ on the fiber $\mu^{-1}(2) = \{2, 3, 4\}$. Right: splitting $2 \in K_4$ into $(2, 0)$ and $(2, 2)$ factors $\mu = \pi_V \circ \mu_q$ through $K(V)$ so that $q = \mu_q^*(\rho_V)$.}
\label{fig:refine}
\end{figure}
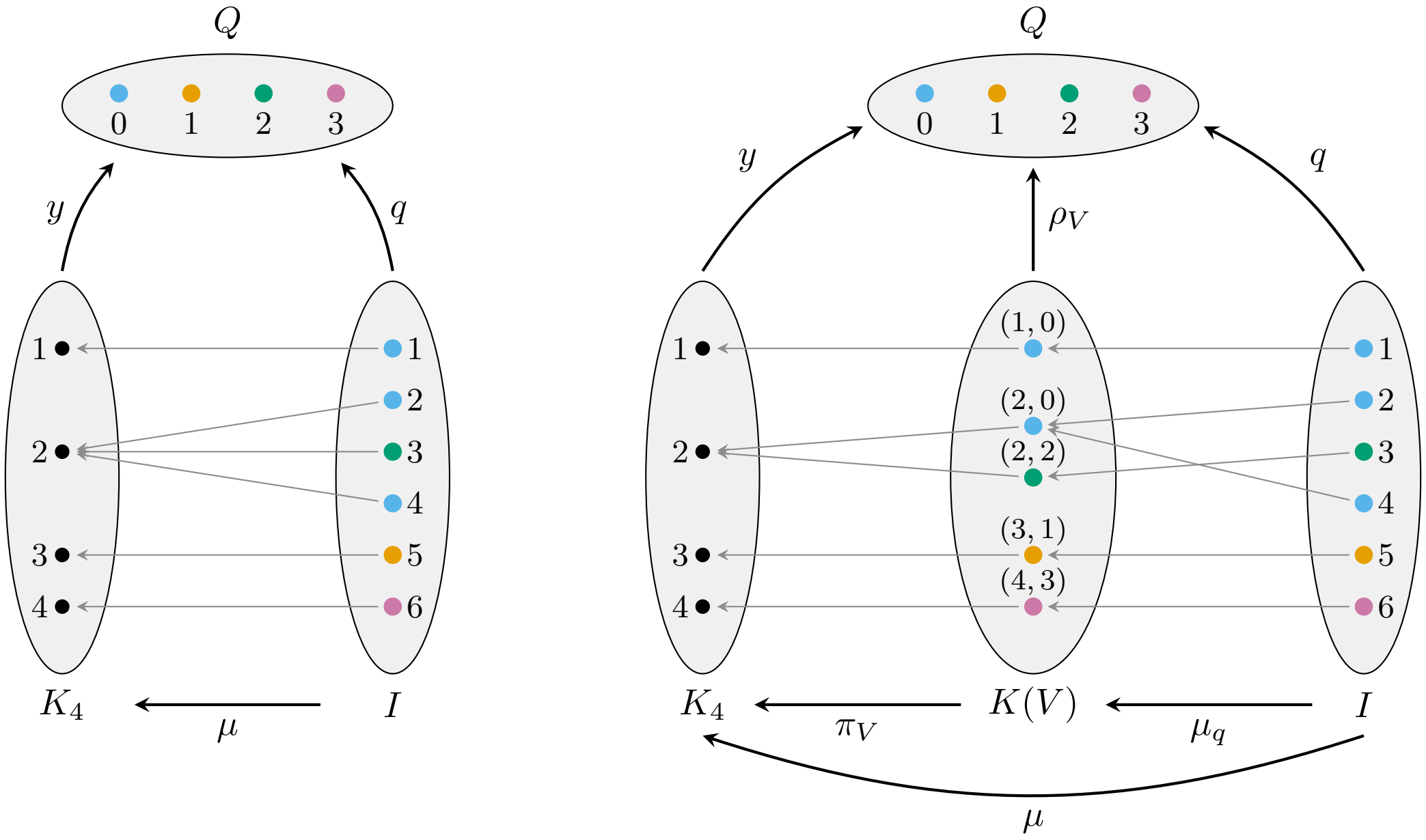

\begin{example}\label{ex:refine}
Let $I = \{1, \dots, 6\}$, let $\mu \colon I \to K_4$ send $1 \mapsto 1$, $\{2, 3, 4\} \mapsto 2$, $5 \mapsto 3$, $6 \mapsto 4$, and let $q = 002013$. Then $V = (\{0\}, \{0, 2\}, \{1\}, \{3\})$ and $|K(V)| = 5$, with
\[
K(V) = \{(1, 0),\, (2, 0),\, (2, 2),\, (3, 1),\, (4, 3)\}.
\]
Listing the coordinates of $K(V)$ in this order, $\pi_V^*(y_1 y_2 y_3 y_4) = y_1 y_2 y_2 y_3 y_4$ and $\rho_V = 00213$. Here $\pi_V^*$ sends cells of $Q^{K_4}$ to $Q^{K(V)}$, and the pullback $\mu_q^*$ for $\mu_q(i) \colonequals (\mu(i), q_i)$ sends cells of $Q^{K(V)}$ to $Q^I$, taking each $\pi_V^*(y)$ to $\mu^*(y)$ and $\rho_V = 00213$ to $q = 002013$. Figure~\ref{fig:refine} shows this example.
\end{example}

\begin{figure}[ht]
\centering
\begin{tikzpicture}[line join=round, >=stealth, font=\footnotesize]
\begin{scope}[shift={(0,3.35)}]
  \foreach \a in {0,...,3} {
    \draw[fill=pull0!75!white] (0.65*\a,0) rectangle +(0.65,0.65);
    \node at (0.65*\a+0.325,0.325) {$\a$};
  }
  \node[font=\normalsize] at (1.3,1.1) {$Q^K$};
\end{scope}
\draw[->, thick] (2.85,3.675) -- node[above, font=\normalsize] {$\pi_V^*$} (3.95,3.675);
\begin{scope}[shift={(4.4,2.375)}]
  \foreach \a in {0,...,3} \foreach \b in {0,...,3} {
    \draw[fill=black!10] (0.65*\a,0.65*\b) rectangle +(0.65,0.65);
    \ifnum\a=\b \draw[fill=pull0!75!white] (0.65*\a,0.65*\b) rectangle +(0.65,0.65); \fi
  }
  \draw[fill=pull1!85!white] (0,0.65) rectangle +(0.65,0.65);
  \foreach \a in {0,...,3} \foreach \b in {0,...,3} \node at (0.65*\a+0.325,0.65*\b+0.325) {$\a\b$};
  \node[font=\normalsize] at (1.3,3.05) {$Q^{K(V)}$};
\end{scope}
\draw[->, thick] (7.25,3.675) -- node[above, font=\normalsize] {$\mu_q^*$} (8.35,3.675);
\begin{scope}[shift={(8.7,0)}]
  \foreach \c in {0,...,3} {
    \begin{scope}[shift={(0,1.9*\c)}, x={(0.85cm,0cm)}, y={(0.4cm,0.4cm)}]
      \foreach \a in {0,...,3} {
        \fill[black!10] (\a,\a) -- ++(1,0) -- ++(0,1) -- ++(-1,0) -- cycle;
        \ifnum\a=\c \fill[pull0!75!white] (\a,\a) -- ++(1,0) -- ++(0,1) -- ++(-1,0) -- cycle; \fi
      }
      \ifnum\c=1 \fill[pull1!85!white] (0,0) -- ++(1,0) -- ++(0,1) -- ++(-1,0) -- cycle; \fi
      \foreach \a in {0,...,3} \node[font=\scriptsize] at (\a+0.5,\a+0.5) {$\a\a\c$};
      \foreach \t in {0,...,4} \draw (\t,0) -- (\t,4) (0,\t) -- (4,\t);
      \node[right] at (4.3,2) {$x_3 = \c$};
    \end{scope}
  }
  \begin{scope}[x={(0.85cm,0cm)}, y={(0.4cm,0.4cm)}]
    \draw[->] (0,-0.5) -- (1.2,-0.5) node[right] {$x_1$};
    \draw[->] (-0.3,0) -- (-0.3,1.6) node[above] {$x_2$};
  \end{scope}
  \node[font=\normalsize] at (2.5,7.65) {$Q^I$};
\end{scope}
\end{tikzpicture}
\caption{The boards $Q^K$, $Q^{K(V)}$, and $Q^I$ for $K = \{1\}$, $I = \{1, 2, 3\}$, and $q = 001$, with $K(V) = \{(1, 0), (1, 1)\}$, $\pi_V^*(y_1) = y_1 y_1$, and $\mu_q^*(y_1 y_2) = y_1 y_1 y_2$. Blue: the cells of $Q^K$ and their images, forming $T_{\pi_V}$ in $Q^{K(V)}$ and $T_\mu$ in $Q^I$. Orange: $\rho_V = 01$ and its image $q$. The labeled cells of $Q^I$ form $T_{\mu_q}$, which contains both $T_\mu$ and $q$.}
\label{fig:boards}
\end{figure}
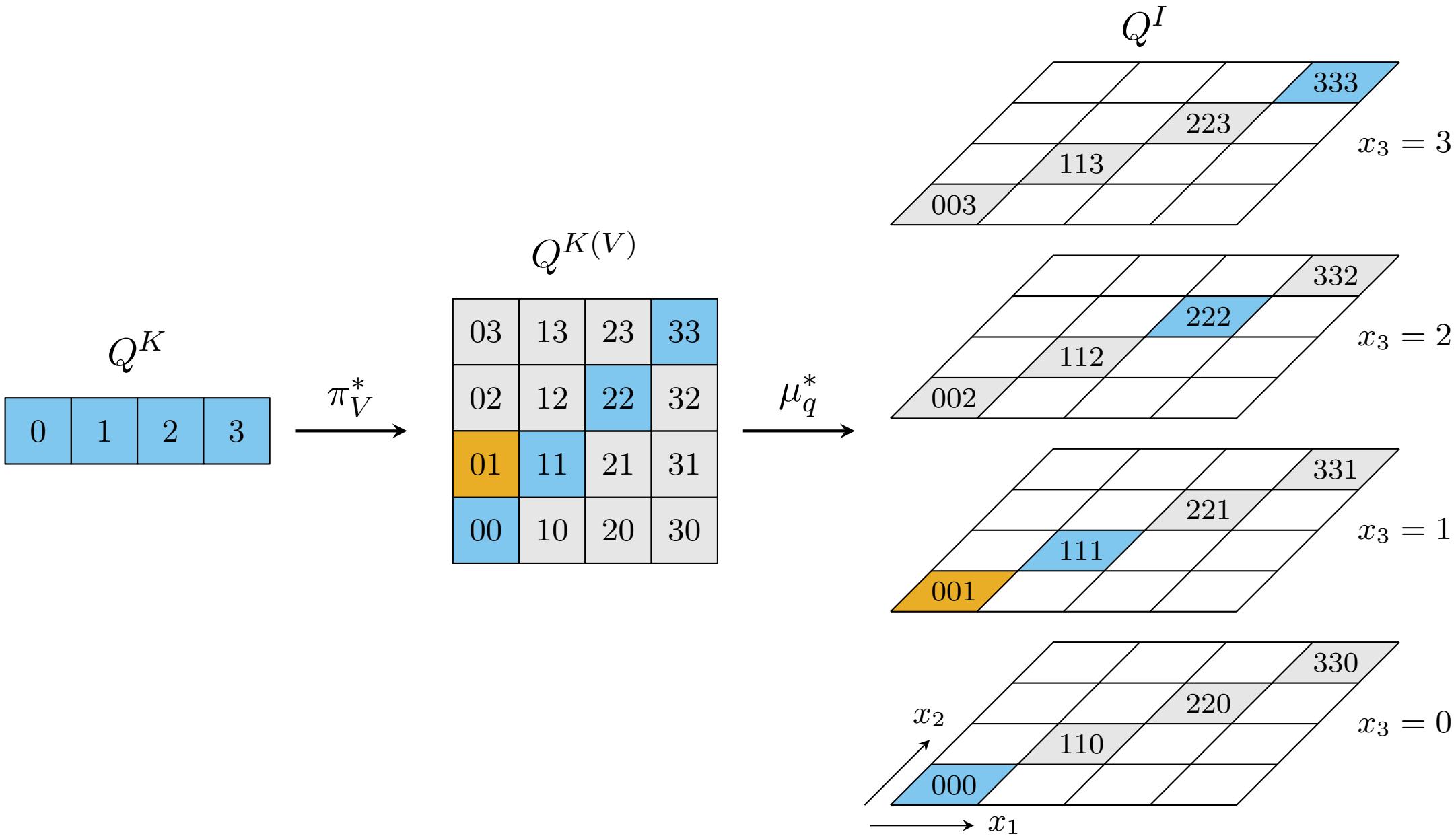

Next, we lift a position $P$ on $Q^{K_4}$ to the refined board $Q^{K(V)}$ and adjoin $\rho_V$ as O's reply. Let $P = (X, O)$ be a position on $Q^{K_4}$ with O to move and no winning cell for O, and let $V = (V_1, \dots, V_4)$ be a quadruple of non-empty subsets of $Q$ such that $\rho_V \notin \pi_V^* X \cup \pi_V^* O$. To check that this yields a valid position, we claim that $\pi_V^* O \cup \{\rho_V\}$ does not contain a line. Indeed, if $|V_k| > 1$ for some $k$, then $\rho_V$ is not constant on $\pi_V^{-1}(k)$, so $\rho_V \notin T_{\pi_V}$. By Lemma~\ref{lem:lines}(b), every line through $\rho_V$ meets $T_{\pi_V}$ in at most one cell and hence cannot be contained in $\pi_V^* O \cup \{\rho_V\}$. If instead all $V_k$ are singletons, then $\pi_V \colon K(V) \to K_4$ is a bijection, so $\pi_V^*$ is a bijection with image $T_{\pi_V} = Q^{K(V)}$. Since $\rho_V \notin \pi_V^* X \cup \pi_V^* O$, the unique cell $c \in Q^{K_4}$ with $\pi_V^*(c) = \rho_V$ is empty in $P$. By Lemma~\ref{lem:lines}(b), every line $L \subseteq \pi_V^* O \cup \{\rho_V\} \subseteq T_{\pi_V}$ has the form $L = \pi_V^*(L')$ for a line $L'$ of $Q^{K_4}$. By injectivity of $\pi_V^*$, we have $L' \subseteq O \cup \{c\}$, contradicting that O has no winning cell in $P$. We therefore define the position $P[V]$ on $Q^{K(V)}$ with X to move by
\[
P[V] \colonequals \big(\pi_V^* X,\, \pi_V^* O \cup \{\rho_V\}\big).
\]
We call $V$ \emph{isolated} if $\rho_V$ is isolated from $T_{\pi_V}$ in $Q^{K(V)}$. Figure~\ref{fig:boards} shows the three boards $Q^K$, $Q^{K(V)}$, and $Q^I$ in a smaller example, with a single fiber in place of four.

To apply Theorem~\ref{thm:lifting} after O replies with $q$, we must express the new position on $Q^I$ as a pullback of $P[V]$ and deduce when $q$ is isolated from $T_\mu$. The next lemma establishes both.
\begin{lemma}\label{lem:compress}
Let $P = (X, O)$ be a position on $Q^{K_4}$ with O to move and no winning cell for O, let $\mu \colon I \to K_4$ be a surjection, and let $q \in Q^I \setminus (\mu^* X \cup \mu^* O)$. Define $V = (V_1, \dots, V_4)$ by $V_k \colonequals \{q_i : \mu(i) = k\}$. Then $\mu_q \colon I \to K(V)$ given by $\mu_q(i) \colonequals (\mu(i), q_i)$ is surjective and
\[
(\mu^* X,\, \mu^* O \cup \{q\}) = \mu_q^*(P[V]).
\]
Moreover, if $V$ is isolated, then $q$ is isolated from $T_\mu$.
\end{lemma}

\begin{proof}
By definition of $V_k$, every $(k, v) \in K(V)$ equals $(\mu(i), q_i)$ for some $i \in I$, so $\mu_q$ is surjective. For every $i \in I$, we have $(\pi_V \circ \mu_q)(i) = \mu(i)$ and $(\rho_V \circ \mu_q)(i) = q_i$. Hence $\mu^*(y) = y \circ \mu = (y \circ \pi_V) \circ \mu_q = \mu_q^*(\pi_V^*(y))$ for every $y \in Q^{K_4}$, and $\mu_q^*(\rho_V) = q$. Applying $\mu_q^*$ componentwise to $P[V]$, we obtain
\begin{align*}
(\mu^* X,\, \mu^* O \cup \{q\})
&= \big(\mu_q^*(\pi_V^* X),\, \mu_q^*(\pi_V^* O) \cup \{\mu_q^*(\rho_V)\}\big) \\
&= \big(\mu_q^*(\pi_V^* X),\, \mu_q^*(\pi_V^* O \cup \{\rho_V\})\big) \\
&= \mu_q^*(P[V]).
\end{align*}

If $V$ is isolated, then $\rho_V \notin T_{\pi_V}$. Since $\mu_q^*$ is injective and $\mu_q^*(T_{\pi_V}) = T_\mu$, we get $q = \mu_q^*(\rho_V) \notin T_\mu$. If a line $L$ of $Q^I$ contained $q$ and some $z \in T_\mu$, then $L$ would contain two distinct cells of $T_{\mu_q} \supseteq T_\mu \cup \{q\}$. By Lemma~\ref{lem:lines}(b), $L = \mu_q^*(L')$ for a line $L'$ of $Q^{K(V)}$ containing $\rho_V$ and meeting $T_{\pi_V}$, contradicting the isolation of $V$.
\end{proof}

Fiber refinement can produce unnecessarily large boards $Q^{K(V)}$, as the same value of $q$ may appear on multiple fibers. Whenever two coordinates of $K_4$ agree on every cell in $X \cup O$, we can reassign indices of $I$ between their fibers without changing $(\mu^* X, \mu^* O)$ so that each value of $q$ appears on fewer fibers, reducing $|K(V)|$. The next definition formalizes which coordinates may exchange indices and which quadruples may replace $V$.
\begin{definition}[Twins and pattern ordering]\label{def:twins}
Given a position $P = (X, O)$ on $Q^{K_4}$, coordinates $k, l \in K_4$ are \emph{twins} with respect to $P$ if $x_k = x_l$ for every $x \in X \cup O$. For each twin equivalence class $C \subseteq K_4$, each $v \in Q$, and each quadruple $V = (V_1, \dots, V_4)$ of non-empty subsets of $Q$, set
\[
\mult_C(V, v) \colonequals |\{k \in C : v \in V_k\}|.
\]
We write $V' \le V$ if, for every twin class $C$ and every $v \in Q$:
\begin{itemize}
    \item $1 \le \mult_C(V', v) \le \mult_C(V, v)$ whenever $\mult_C(V, v) > 0$;
    \item $\mult_C(V', v) = 0$ whenever $\mult_C(V, v) = 0$.
\end{itemize}
\end{definition}

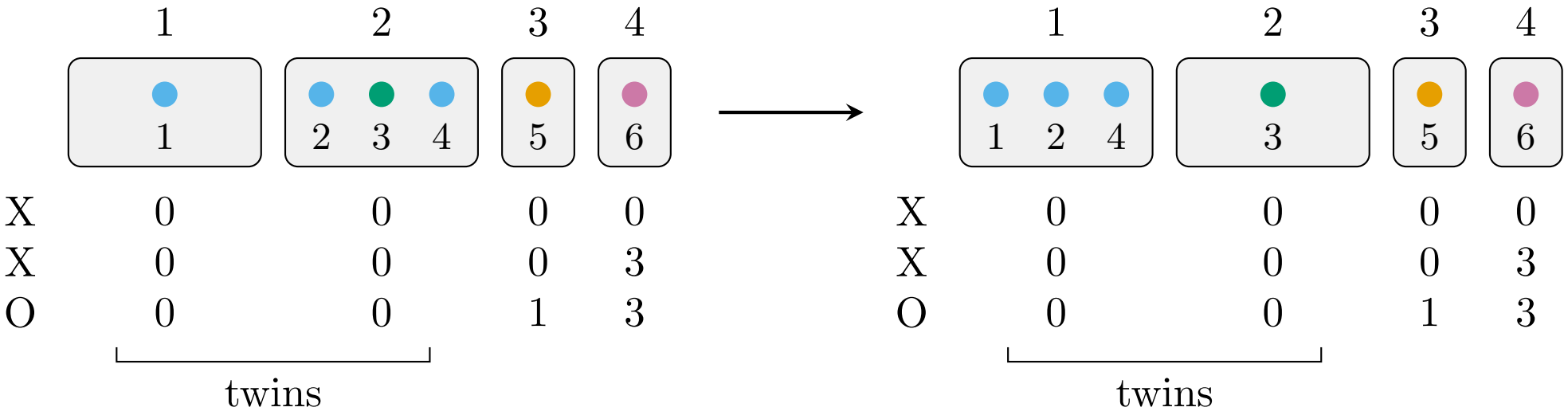
\begin{figure}[ht]
\centering
\begin{tikzpicture}[>=stealth, font=\small]
\newcommand{\fiber}[5]{
  \draw[fill=black!6, rounded corners=3pt] (#2,0) rectangle +(#3,0.9);
  \node at (#2+#3/2,1.2) {$#1$};
  \foreach \i/\p/\v in {#4} {
    \fill[pull\v] (\p,0.6) circle (3pt);
    \node[font=\footnotesize] at (\p,0.25) {$\i$};
  }
  \foreach \s [count=\n] in {#5} \node at (#2+#3/2,0.05-0.42*\n) {$\s$};}
\newcommand{\twinclass}{
  \draw (0.4,-1.5) -- (0.4,-1.62) -- (3,-1.62) -- (3,-1.5);
  \node[below] at (1.7,-1.62) {twins};
  \foreach \w [count=\n] in {X,X,O} \node at (-0.4,0.05-0.42*\n) {\w};}
\twinclass
\fiber{1}{0}{1.6}{1/0.8/0}{0,0,0}
\fiber{2}{1.8}{1.6}{2/2.1/0,3/2.6/2,4/3.1/0}{0,0,0}
\fiber{3}{3.6}{0.6}{5/3.9/1}{0,0,1}
\fiber{4}{4.4}{0.6}{6/4.7/3}{0,3,3}
\draw[->, thick] (5.4,0.45) -- (6.6,0.45);
\begin{scope}[shift={(7.4,0)}]
  \twinclass
  \fiber{1}{0}{1.6}{1/0.3/0,2/0.8/0,4/1.3/0}{0,0,0}
  \fiber{2}{1.8}{1.6}{3/2.6/2}{0,0,0}
  \fiber{3}{3.6}{0.6}{5/3.9/1}{0,0,1}
  \fiber{4}{4.4}{0.6}{6/4.7/3}{0,3,3}
\end{scope}
\end{tikzpicture}
\caption{Twin reduction for $q = 002013$ and $P = (\{0000, 0003\}, \{0013\})$. Each box is a fiber, containing its indices $i \in I$ colored by $q_i$. Each row below is a stone of $P$, showing its value on each fiber. Fibers $1$ and $2$ are twins because every stone takes the same value on both. Moving $2$ and $4$ from fiber $2$ to fiber $1$ therefore changes no stone, and makes $q$ constant on every fiber.}
\label{fig:twins}
\end{figure}

\begin{example}\label{ex:twins}
We return to Example~\ref{ex:refine}, where $I = \{1, \dots, 6\}$, $\mu$ sends $1 \mapsto 1$, $\{2, 3, 4\} \mapsto 2$, $5 \mapsto 3$, $6 \mapsto 4$, and $q = 002013$, giving $V = (\{0\}, \{0, 2\}, \{1\}, \{3\})$ with $|K(V)| = 5$. Suppose $C = \{1, 2\}$ is a twin class with respect to $P$, as for $P = (\{0000, 0003\}, \{0013\})$. Reassigning all indices $i \in \mu^{-1}(C)$ with $q_i = 0$ to fiber~$1$ yields a new surjection $\mu'$ sending $\{1, 2, 4\} \mapsto 1$, $3 \mapsto 2$, $5 \mapsto 3$, $6 \mapsto 4$. This gives $V' = (\{0\}, \{2\}, \{1\}, \{3\}) \le V$, lowering $|K(V)|$ from $5$ to $4$ without moving any stone of $P$. Figure~\ref{fig:twins} shows this reduction.
\end{example}

The next lemma confirms that every quadruple $V' \le V$ can be obtained by reassigning indices within twin classes.
\begin{lemma}\label{lem:twins}
Under the hypotheses of Lemma~\ref{lem:compress}, if $V' = (V'_1, \dots, V'_4)$ is a quadruple of non-empty subsets of $Q$ satisfying $V' \le V$, then there exists a surjection $\mu' \colon I \to K_4$ such that $\mu'^* x = \mu^* x$ for all $x \in X \cup O$ and $\{q_i : \mu'(i) = k\} = V'_k$ for all $k \in K_4$.
\end{lemma}

\begin{proof}
For each twin class $C \subseteq K_4$ and $v \in Q$, let $I_{C, v} \colonequals \{i \in I : \mu(i) \in C \text{ and } q_i = v\}$. By definition of $V_k$, each $k \in C$ with $v \in V_k$ contributes at least one element to $I_{C, v}$, so $|I_{C, v}| \ge \mult_C(V, v) \ge \mult_C(V', v)$, and $I_{C, v} = \emptyset$ if and only if $\mult_C(V', v) = 0$. For each pair $(C, v)$ with $\mult_C(V', v) > 0$, choose a surjection $f_{C, v} \colon I_{C, v} \to \{k \in C : v \in V'_k\}$. Since the non-empty sets $I_{C, v}$ partition $I$, defining $\mu'(i) \colonequals f_{C, v}(i)$ for $i \in I_{C, v}$ yields a map $\mu' \colon I \to K_4$. Fix $k \in K_4$ and let $C$ be its twin class. By construction, any $i \in I$ with $\mu'(i) = k$ and $q_i = v$ lies in $I_{C, v}$ and satisfies $v \in V'_k$; conversely, if $v \in V'_k$, then $\mult_C(V', v) > 0$ and surjectivity of $f_{C, v}$ yields some $i \in I_{C, v}$ with $\mu'(i) = k$ and $q_i = v$. Thus $\{q_i : \mu'(i) = k\} = V'_k$. Because every $V'_k$ is non-empty, each fiber $(\mu')^{-1}(k)$ is non-empty, so $\mu'$ is surjective. Finally, since $\mu'$ only reassigns indices within each twin class $C$, every $x \in X \cup O$ satisfies $\mu'^* x = \mu^* x$.
\end{proof}

We now combine Lemmas~\ref{lem:compress} and~\ref{lem:twins} with Theorem~\ref{thm:lifting} to reduce all legal replies of O across every board $Q^I$ to a finite case analysis over quadruples $V$. In the proposition below, $S \subseteq K_4$ and $E$ are auxiliary parameters that will be used in Section~\ref{sec:computation} to record fibers known to be singletons and exceptional replies requiring one further move from X.

\begin{proposition}\label{prop:compress}
Let $P = (X, O)$ be a position on $Q^{K_4}$ with O to move and no winning cell for O, let $E \subseteq Q^{K_4} \setminus (X \cup O)$, and let $S \subseteq K_4$. Suppose that:
\begin{enumerate}
    \item[(i)] $P$, with X to move instead, lies in $\mathcal{W}$;
    \item[(ii)] for every quadruple $V = (V_1, \dots, V_4)$ of non-empty subsets of $Q$ with $|V_k| = 1$ for all $k \in S$ and $\rho_V \notin \pi_V^* X \cup \pi_V^* O$, there exists a quadruple $V' \le V$ of non-empty subsets of $Q$ such that at least one of the following holds:
    \begin{itemize}
        \item $V'$ is isolated;
        \item $P[V'] \in \mathcal{W}$;
        \item $\rho_{V'} \in \pi_{V'}^* E$.
    \end{itemize}
\end{enumerate}
Let $\mu \colon I \to K_4$ be a surjection with $|\mu^{-1}(k)| = 1$ for all $k \in S$, and consider the position $(\mu^* X, \mu^* O)$ on $Q^I$ with O to move. After any legal reply $q \in Q^I$ of O, either X has a winning strategy, or there exist $e \in E$ and a surjection $\mu' \colon I \to K_4$ such that $q = \mu'^*(e)$ and $\mu'^* x = \mu^* x$ for all $x \in X \cup O$. In the first case, the number of moves X needs to win is bounded by a finite constant depending only on $P$.
\end{proposition}

\begin{proof}
Define $V$ and $\mu_q \colon I \to K(V)$ from $\mu$ and $q$ as in Lemma~\ref{lem:compress}. Since $|\mu^{-1}(k)| = 1$ for all $k \in S$, we have $|V_k| = 1$ for all $k \in S$. Moreover, if $\rho_V = \pi_V^*(x)$ for some $x \in X \cup O$, then applying $\mu_q^*$ would give $q = \mu_q^*(\rho_V) = \mu_q^*(\pi_V^*(x)) = \mu^*(x)$, contradicting that $q$ is empty in $(\mu^* X, \mu^* O)$. Hence $\rho_V \notin \pi_V^* X \cup \pi_V^* O$. Hypothesis~(ii) therefore supplies $V' \le V$, and Lemma~\ref{lem:twins} gives a surjection $\mu' \colon I \to K_4$ with $\mu'^* x = \mu^* x$ for all $x \in X \cup O$ and $\{q_i : \mu'(i) = k\} = V'_k$ for all $k \in K_4$. In particular, $P[V']$ is well-defined.

Inspecting the three cases in~(ii):
\begin{itemize}
    \item If $V'$ is isolated, Lemma~\ref{lem:compress} implies $q$ is isolated from $T_{\mu'}$, and Theorem~\ref{thm:lifting} applied to~(i) and $\mu'$ gives X a winning strategy from $(\mu'^* X, \mu'^* O \cup \{q\}) = (\mu^* X, \mu^* O \cup \{q\})$.
    \item If $P[V'] \in \mathcal{W}$, Lemma~\ref{lem:compress} gives $(\mu^* X, \mu^* O \cup \{q\}) = (\mu'_q)^*(P[V'])$, and Theorem~\ref{thm:lifting} applied to $P[V']$ and $\mu'_q$ gives X a winning strategy.
    \item Otherwise, $\rho_{V'} = \pi_{V'}^*(e)$ for some $e \in E$, in which case $q = (\mu'_q)^*(\rho_{V'}) = (\mu'_q)^*(\pi_{V'}^*(e)) = \mu'^*(e)$.
\end{itemize}
In the first two cases, Theorem~\ref{thm:lifting} bounds the number of moves X needs by a finite constant depending only on $P$ or on $P[V']$, respectively. Since there are finitely many quadruples $V'$ of non-empty subsets of $Q$, the maximum of these bounds over $P$ and all quadruples $V'$ for which $P[V'] \in \mathcal{W}$ is a finite constant depending only on $P$.
\end{proof}

\section{The Strategy and Computation}\label{sec:computation}

\subsection{The Opening Strategy and Proof of Theorem~\ref{thm:main}}

Let $I$ be any index set (finite or infinite) with $|I| \ge 4$. Player X opens at $0^I$, and O replies at some $p_1 \in Q^I \setminus \{0^I\}$.

Since $p_1$ takes at most four values and $|I| \ge 4$, the non-empty level sets $I_a \colonequals \{i \in I : (p_1)_i = a\}$, $a \in Q$, partition $I$ into $m \le 4$ parts. To refine this into a partition of $I$ into four non-empty parts, we repeat the following $4 - m$ times: choose a part of size at least $2$, which exists because $|I| \ge 4$; remove one element $i$ from it; and add $\{i\}$ as a new singleton part. Labeling the four resulting parts by $K_4$ defines a surjection $\mu \colon I \to K_4$ and a word $\hat{p}_1 \in Q^{K_4} \setminus \{0000\}$ with $p_1 = \mu^*(\hat{p}_1)$. Because each symbol $a \in Q$ starts with at most one level set $I_a$ and every new part created during the refinement is a singleton, for each $a \in Q$, at most one $k \in K_4$ with $\hat{p}_{1,k} = a$ has $\vert{}\mu^{-1}(k)\vert{} > 1$.

Relabeling the four parts permutes the symbols of $\hat{p}_1$ without changing $p_1$, so $\hat{p}_1$ may be interpreted as a multiset of symbols. Moreover, exchanging the symbols $1$ and $2$ in every coordinate is an automorphism of the line hypergraph of $Q^I$ fixing $0^I$, since this exchange commutes with $a \mapsto \bar{a}$. Up to this automorphism, the $34$ non-zero multisets of size $4$ from $Q$ fall into $21$ orbits, with $8$ fixed by $1 \leftrightarrow 2$ and $13$ non-trivial pairs, represented in Table~\ref{tab:opening}.

\begin{table}[ht]
\centering
\small
\begin{tabular}{@{}lll@{}}
\toprule
$\hat{p}_1$ & $\hat{x}_2$ & Exceptional replies and third moves $e \to \hat{x}_3$ \\
\midrule
$0001$ & $3000$ & $1000 \to 0030$,\; $2000 \to 0030$ \\
$0003$ & $0030$ & $0010 \to 0300$,\; $0020 \to 0300$,\; $3330 \to 3303$ \\
$0011$ & $0010$ & $0020 \to 0110$,\; $0030 \to 0110$ \\
$0012$ & $3000$ & $1000 \to 0003$,\; $2000 \to 0003$ \\
$0013$ & $0003$ & $0001 \to 0030$,\; $0002 \to 0030$ \\
$0033$ & $0300$ & $0100 \to 0003$,\; $0200 \to 0003$ \\
$0111$ & $3000$ & $1000 \to 0003$,\; $2000 \to 0003$ \\
$0112$ & $3000$ & $1000 \to 0003$,\; $2000 \to 0003$ \\
$0113$ & $0003$ & $0001 \to 0030$,\; $0002 \to 0030$ \\
$0123$ & $0003$ & $0001 \to 0030$,\; $0002 \to 0030$ \\
$0133$ & $0003$ & $0001 \to 0030$,\; $0002 \to 0030$ \\
$0333$ & $3000$ & $1000 \to 0003$,\; $2000 \to 0003$ \\
$1111$ & $0001$ & $0002 \to 0011$,\; $0003 \to 0011$,\; $1112 \to 0011$,\; $1113 \to 0011$,\; $3333 \to 0011$ \\
$1112$ & $0330$ & $0110 \to 0130$,\; $0220 \to 0030$ \\
$1113$ & $0003$ & $0001 \to 0030$,\; $0002 \to 0030$,\; $1111 \to 0012$ \\
$1122$ & $0303$ & $0101 \to 0003$,\; $0202 \to 0003$ \\
$1123$ & $0003$ & $0001 \to 0030$,\; $0002 \to 0030$ \\
$1133$ & $0003$ & $0001 \to 0030$,\; $0002 \to 0030$ \\
$1233$ & $0003$ & $0001 \to 0030$,\; $0002 \to 0030$ \\
$1333$ & $0003$ & $0001 \to 0030$,\; $0002 \to 0030$ \\
$3333$ & $0003$ & $0001 \to 0030$,\; $0002 \to 0030$ \\
\bottomrule
\end{tabular}
\caption{The opening strategy. After $0000$ and O's reply $\hat{p}_1$, player X plays $\hat{x}_2$. Against each exceptional second reply $e$, player X plays the indicated third move $\hat{x}_3$. All other replies are met by threat-based wins.}
\label{tab:opening}
\end{table}

For each representative $\hat{p}_1$ in Table~\ref{tab:opening}, let $\hat{x}_2 \in Q^{K_4}$ be X's second move, and for each exceptional reply $e$ in that row, let $\hat{x}_3 \in Q^{K_4}$ be X's third move.

Since fibers sharing the same value $a$ are interchangeable before X plays $\hat{x}_2$, we may permute their labels in $K_4$ so that any fiber of size greater than~$1$ is assigned to a single designated coordinate: the first $k \in K_4$ with $\hat{p}_{1,k} = a$ and $\hat{x}_{2,k} = 0$, or simply the first $k \in K_4$ with $\hat{p}_{1,k} = a$ if no such coordinate exists. The remaining coordinates form a set $S \subseteq K_4$ whose fibers are guaranteed to be singletons, with $|\mu^{-1}(k)| = 1$.

\begin{example}\label{ex:singletons}
Consider the first row of Table~\ref{tab:opening} ($\hat{p}_1 = 0001$, $\hat{x}_2 = 3000$). For $a = 0$, the coordinates with $\hat{p}_{1,k} = 0$ are $1, 2, 3$, and the first among them with $\hat{x}_{2,k} = 0$ is $k = 2$; for $a = 1$, the only coordinate with $\hat{p}_{1,k} = 1$ is $k = 4$. Thus fibers $2$ and $4$ may have size greater than~$1$, while the remaining coordinates $S = \{1, 3\}$ are guaranteed to be singletons.
\end{example}

Player X plays $x_2 \colonequals \mu^*(\hat{x}_2)$ from Table~\ref{tab:opening}. If O's second reply takes the form $\mu'^*(e)$ for an exceptional cell $e$ in that row, with $\mu'$ from Proposition~\ref{prop:compress}, X plays $\mu'^*(\hat{x}_3)$.

\begin{proposition}[Computer-assisted]\label{prop:comp}
The hypotheses of Proposition~\ref{prop:compress} hold in each of the following cases:
\begin{enumerate}
    \item[(a)] for each of the $21$ rows of Table~\ref{tab:opening}, the position $(\{0000, \hat{x}_2\},\allowbreak \{\hat{p}_1\})$, with $S$ defined as above and $E$ the set of exceptional replies in that row;
    \item[(b)] for each of the $47$ exceptional replies $e$ in Table~\ref{tab:opening}, the position $(\{0000, \hat{x}_2, \hat{x}_3\},\allowbreak \{\hat{p}_1, e\})$, with $S = E = \emptyset$.
\end{enumerate}
Moreover, the resulting winning strategies from Proposition~\ref{prop:compress} require at most $23$ further moves of X in~(a) and at most $22$ further moves in~(b).
\end{proposition}

\begin{proof}[Proof of Theorem~\ref{thm:main}]
Let $|I| \ge 4$ (in particular, $I = \{1, \dots, d\}$ for any $d \ge 4$). In every position of Proposition~\ref{prop:comp}, O has at most two stones and hence no winning cell. After X plays $0^I$, O replies with $p_1 = \mu^*(\hat{p}_1)$, and X plays $\mu^*(\hat{x}_2)$, Proposition~\ref{prop:compress} and the first half of Proposition~\ref{prop:comp} show that for every legal second reply of O, either X immediately obtains a winning strategy, or the position is the image of $(\{0000, \hat{x}_2\}, \{\hat{p}_1, e\})$ under $\mu'$ for one of the $47$ exceptional replies $e$. In the latter case, X plays $\mu'^*(\hat{x}_3)$, and Proposition~\ref{prop:compress} with the second half of Proposition~\ref{prop:comp} ($S = E = \emptyset$) gives X a winning strategy after every third reply of O. The $25$-move bound is the maximum number of X moves across all winning trees in the verified certificate, including the opening and final winning moves.
\end{proof}

\subsection{Size of the Computation}

Proposition~\ref{prop:comp} involves $21 + 47 = 68$ positions $P$, each with $(2^4 - 1)^4 = 50\,625$ quadruples $V$ of non-empty subsets of $Q$. Since any quadruple with $\vert{}V_k\vert{} \ge 3$ for some $k$ is isolated, every non-isolated quadruple has dimension $\vert{}K(V)\vert{} = \sum_{k=1}^4 \vert{}V_k\vert{} \le 8$. In total, $109\,649$ positions are certified to lie in $\mathcal{W}$.

Forced wins are found by depth-first search over X's threats, and membership in $\mathcal{W}$ by searching candidate moves $y$ with at most three non-forcing moves, excluding moves answering an O threat. In case~(b) of Definition~\ref{def:W}, testing all empty replies $z \in Q^K$ separately is costly in dimensions $6$ to $8$ (up to $4^8 = 65\,536$ cells). The following lemma restricts the search to the \emph{critical cells} that can disrupt X's reserve forced win.

\begin{lemma}\label{lem:crit}
Let $P = (X, O)$ be a position on $Q^I$ with O to move. Suppose that if O passes, X has a forced win $\sigma = (x_1, o_1, \dots, x_{r-1}, o_{r-1}, x_r)$ with distinct final winning cells $c_1, c_2 \in Q^I$. Let $z \in Q^I$ be an empty cell not in $\{x_1, o_1, \dots, x_r, c_1, c_2\}$ that does not lie on a line containing two cells of $O \cup \{o_1, \dots, o_{r-1}\}$. Then $\sigma$ remains a forced win after O plays $z$.
\end{lemma}

\begin{proof}
Since $z \notin \{x_1, o_1, \dots, x_r, c_1, c_2\}$, all cells of $\sigma$ as well as $c_1, c_2$ remain empty until used. Any new winning cell of O created during $\sigma$ by the stone at $z$ requires a line containing $z$ and two stones of $O \cup \{o_1, \dots, o_{r-1}\}$; by hypothesis, no such line exists.
\end{proof}

\subsection{Independent Verification}

The C++ search program outputs a certificate of $5\,336\,825$ nodes witnessing membership in $\mathcal{W}$ for every required position. An independent Rust checker verifies:
\begin{enumerate}
    \item every forced win and move satisfies Definitions~\ref{def:forced} and~\ref{def:W}, checking case~(b) on every critical cell of Lemma~\ref{lem:crit};
    \item optionally, in dimension $4$, case~(b) holds on all $256$ cells without invoking Lemma~\ref{lem:crit};
    \item condition~(i) of Proposition~\ref{prop:compress} holds for all $68$ positions, condition~(ii) holds for every quadruple $V$ to which it applies, and the symmetries of Table~\ref{tab:opening} cover all $255$ replies $\hat{p}_1$;
    \item the maximum number of X moves across all lines of play is at most $25$.
\end{enumerate}

The Rust checker accepts the certificate, replaying $5\,078\,940$ forced wins in about one minute on a single core. 

\subsection{Formal Verification in Lean~4}

Theorem~\ref{thm:main} has been formalized in Lean~4, both for $4^d$ ($d \ge 4$) and for $\{0, 1, 2, 3\}^I$ ($|I| \ge 4$), with the $25$-move bound. The formalization follows Sections~\ref{sec:lines}--\ref{sec:computation}. Corollary~\ref{cor:main} is not formalized, as it relies on Patashnik's theorem for $d = 3$. For Proposition~\ref{prop:comp}, a certificate checker written in Lean and proved sound within Lean runs on a re-encoded copy of the certificate. This check is executed by compiled code via \texttt{native\_decide}, so the formal proof trusts Lean's compiler in addition to its kernel and standard axioms. All code is available at \url{https://github.com/keverage-guan/tictactoe/tree/main/width4}.
\section{Remarks and Open Questions}\label{sec:remarks}

\begin{remark}[Dimension $3$]
The fiber compression of Section~\ref{sec:compression} uses four fibers, because O's first reply $p_1$ may contain all four symbols of $Q$ when $|I| \ge 4$. It therefore requires a surjection $I \to K_4$, which does not exist when $|I| = 3$. Hence, it does not apply to $4^3$, where we rely on Patashnik's theorem~\cite{Pat80}.
\end{remark}

\begin{remark}[Higher widths $n \ge 5$]
Lemma~\ref{lem:lines} and Theorem~\ref{thm:lifting} extend to every width $n \ge 4$ with essentially the same proof; for odd $n$, the lemma uses that distinct symbols $s \neq t$ cannot both equal $(n-1)/2$. For $n \ge 5$, the isolation hypothesis in Theorem~\ref{thm:lifting} can be weakened to $q \notin T_\mu$: a line not contained in $T_\mu$ gives O a winning cell only if O holds at least $n - 2 \ge 3$ of its cells outside $T_\mu$, whereas O holds at most two stones there, namely $q$ and $z$. Thus, for $d_0 \ge n$, a finite opening strategy on $n^{d_0}$ whose replies all reduce to threat-based wins would settle all $n^d$ with $d \ge d_0$ simultaneously, replacing the Hales--Jewett bound on $w(n)$.
\end{remark}
\begin{question}[Computer-free proof]
Is there a computer-free proof that X wins $4^d$ for all $d \ge 4$? A preliminary search shows that in an otherwise empty $4^3$, X to move has a threat-based win from any two collinear X stones with at least one on a space diagonal. In high dimension, X has ample freedom to choose such a sub-board avoiding O's stones, which may bring such a strategy for large $d$ within reach.
\end{question}

\begin{question}[Win numbers for $n \ge 5$]
What is $w(5)$, and is $5^4$ a first-player win (Beck~\cite[Section~3]{Beck08})? Can the lifting method of Section~\ref{sec:lifting} yield an explicit upper bound on $w(5)$ substantially smaller than $\HJ(5, 2)$?
\end{question}

\begin{question}[Row convexity]
Does the row-convexity hypothesis of Golomb and Hales~\cite{GH02}---that $n^d$ being a draw implies $n^{d-1}$ is a draw---hold for all $n \ge 5$? Equivalently, does the least winning dimension of $n^d$ always equal $w(n)$?
\end{question}

\begin{question}[Affine spaces over finite fields]
Do lifting threat-based wins and fiber compression extend to tic-tac-toe on finite affine spaces $\AG(d, F)$~\cite{BGL26}, where lines have $|F|$ points, to yield explicit winning strategies and sharper dimension bounds?
\end{question}

\section*{Use of AI Statement}
The author used Claude Opus 5.5 to assist in developing the proof, write the search and verification programs, create figures, generate formal verification in Lean, and check spelling and grammar. The author takes full responsibility for the accuracy and content of the manuscript.


\begin{thebibliography}{10}

\bibitem{AS92}
L.~V. Allis and P.~N.~A. Schoo,
\emph{Qubic solved again},
in: Heuristic Programming in Artificial Intelligence~3 (H.~J. van den Herik and L.~V. Allis, eds.), Ellis Horwood, 1992, pp.~192--204.

\bibitem{AJ21}
P.~Avadhanam and S.~G. Jena,
\emph{Restricted positional games},
arXiv:2108.12839 (2021).

\bibitem{BGL26}
L.~Bastioni, A.~Giannoni, and J.~Lobillo-Olmedo,
\emph{Thresholds for tic-tac-toe on finite affine spaces},
arXiv:2605.05455 (2026).

\bibitem{Beck08}
J.~Beck,
\emph{Combinatorial Games: Tic-Tac-Toe Theory},
Encyclopedia of Mathematics and its Applications~114, Cambridge University Press, 2008.

\bibitem{CFR26}
N.~Conlon, N.~Farnsworth, and A.~Robertson,
\emph{On Hales--Jewett and related numbers},
arXiv:2607.18111 (2026).

\bibitem{GH02}
S.~W. Golomb and A.~W. Hales,
\emph{Hypercube tic-tac-toe},
in: More Games of No Chance (R.~J. Nowakowski, ed.), MSRI Publications~42, Cambridge University Press, 2002, pp.~167--182.

\bibitem{HJ63}
A.~W. Hales and R.~I. Jewett,
\emph{Regularity and positional games},
Trans. Amer. Math. Soc. \textbf{106} (1963), 222--229.

\bibitem{Lav16}
M.~Lavrov,
\emph{An upper bound for the Hales--Jewett number $HJ(4, 2)$},
SIAM J. Discrete Math. \textbf{30} (2016), 1333--1342.

\bibitem{Mou26}
Y.~Mouhib,
\emph{Upper bounds and bracket ceilings for Hales--Jewett numbers: $HJ(4,2) \le 134$, $HJ_{\mathrm{sym}}(4,2) \le 48$, and $HJ(3,r) < r^{2^r}$},
arXiv:2612.00469 (2026).

\bibitem{Pat80}
O.~Patashnik,
\emph{Qubic: $4 \times 4 \times 4$ tic-tac-toe},
Math. Mag. \textbf{53} (1980), 202--216.

\end{thebibliography}
\end{document}